%% file: main.tex
\documentclass[11pt]{amsart}
\usepackage{amssymb,amsmath,amsfonts,amsthm}
\usepackage[margin=1.1in]{geometry}
\usepackage{tikz}
\usepackage{hyperref}
\input{vd-figures}
\newtheorem{theorem}{Theorem}[section]
\newtheorem{lemma}[theorem]{Lemma}
\newtheorem{proposition}[theorem]{Proposition}
\newtheorem{corollary}[theorem]{Corollary}
\numberwithin{equation}{section}
\newcommand{\ind}{\mathbf{1}}
\newcommand{\Lip}{\operatorname{Lip}}
\title[Volume doubling for graphs with finitely many triangles]
  {Graphs with Nonnegative Ollivier--Ricci Curvature\newline
   and Finitely Many Triangles Are Volume Doubling}
\author{Shuliang Bai}
\address{Beijing Institute of Mathematical Sciences and Applications, Beijing, China}
\email{baishuliang@bimsa.cn}
\author{Haoxuan Cheng}
\address{School of Mathematical Sciences, Fudan University, Shanghai 200433, China}
\email{hxcheng25@m.fudan.edu.cn}
\date{}
\hypersetup{
  hidelinks,
  pdftitle={Graphs with Nonnegative Ollivier--Ricci Curvature and Finitely Many Triangles Are Volume Doubling},
  pdfauthor={Shuliang Bai and Haoxuan Cheng}
}
\begin{document}
\begin{abstract}
We prove volume doubling for counting measure on connected simple graphs of bounded degree and nonnegative Ollivier--Ricci curvature for the half-lazy simple random walk, provided the graph has only finitely many triangles. For infinite graphs, the doubling constant depends only on the degree bound and the graph-distance diameter of the set of vertices on triangles.
\end{abstract}
\maketitle

\section{Introduction}

Volume doubling asks for a bound on the size ratio of two concentric balls of radii \(2r\) and \(r\), uniform over the center and radius. On complete Riemannian manifolds of nonnegative Ricci curvature, Bishop--Gromov comparison gives volume doubling \cite[Remark~4.2]{zhou}. Ollivier asked for an analogue of Bishop--Gromov comparison for coarse Ricci curvature in his 2010 survey \cite[Problem~L]{ollivier-survey}. For graphs of bounded degree, the volume-doubling question asks whether nonnegative Ollivier--Ricci curvature gives a uniform bound on these ratios. We prove that it does when the graph has finitely many triangles. Under local conditions on the transition probabilities, Delmotte's characterization of parabolic Harnack inequalities and Gaussian heat-kernel bounds for reversible walks uses doubling and a scale-invariant Poincar\'e inequality \cite{delmotte}.

Ollivier introduced coarse Ricci curvature as a Wasserstein contraction coefficient for Markov kernels \cite{ollivier}. Lin, Lu and Yau defined a curvature for graphs by rescaling the Ollivier curvature as the holding probability tends to one \cite{lin-lu-yau}. Bourne, Cushing, Liu, M\"unch and Peyerimhoff described the piecewise-linear dependence on the holding probability \cite{bourne-et-al}. In particular, for the half-lazy simple random walk on an unweighted graph, the sign of the Ollivier curvature agrees with that of the Lin--Lu--Yau curvature. M\"unch and Wojciechowski expressed the latter in terms of the graph Laplacian acting on Lipschitz functions \cite{munch-wojciechowski}. For the non-lazy walk, Jost and Liu bounded edge curvature in terms of the endpoint degrees and the number of common neighbors \cite{jost-liu}. For an edge with equal-degree endpoints, Hehl gave an exact formula for Lin--Lu--Yau curvature using an optimal assignment between the two sets of neighbors left after removing the endpoints and their common neighbors \cite[Theorem~1.1]{hehl}.

Paeng obtained bounds for volume and diameter in finite graphs under curvature bounds \cite{paeng}. Benson, Ralli and Tetali refined shell-volume estimates and formulated a lattice comparison conjecture for regular graphs \cite{benson-ralli-tetali}. Salez proved that bounded-degree expanders cannot have nonnegative Ollivier--Ricci curvature \cite{salez-expanders}. For vertex-transitive graphs of nonnegative curvature, Brena, Hutchcroft and M\"unch proved polynomial growth and metric doubling \cite[Theorem~1.1 and Corollary~4.9]{brena-hutchcroft-munch}. Transitivity makes balls of a given radius equicardinal, so the covering bound also gives volume doubling in that setting. Zhou obtained a pointwise subexponential volume bound for general bounded-degree graphs of nonnegative curvature and proved volume doubling under an additional uniform diffusive displacement bound \cite[Theorems~2.1, 2.5 and~2.6]{zhou}. Polynomial upper bounds in this generality were obtained by Bai, Cheng and Hua \cite{bai-cheng-hua} and by Ding, Liu and Zhou \cite{ding-liu-zhou}.

On graphs with bounded geometry and nonnegative curvature, Jost, M\"unch and Rose proved the bounded Liouville property \cite{jost-munch-rose}, and M\"unch proved a reverse Poincar\'e estimate for the heat semigroup \cite{munch-smoothing}. For unweighted bounded-degree graphs of nonnegative Lin--Lu--Yau curvature, Bai, Cheng and Hua proved the positive and sublinear Liouville theorems and finite dimensionality at each fixed polynomial growth order, using polynomial volume bounds and random-walk couplings \cite{bai-cheng-hua-liouville}. Volume doubling has also been obtained under the Bakry--\'Emery condition \(\mathrm{CD}(0,\infty)\). Blachar, Pajot and Salez treated edge-regular graphs \cite{blachar-pajot-salez}, while Guo, Huang and Huang proved doubling and a Poincar\'e inequality for bounded-degree graphs with this condition for the unnormalized Laplacian \cite{guo-huang-huang}.

Throughout the paper, \(G=(V,E)\) denotes a connected simple graph with unit edge lengths and maximum degree at most \(D\), where \(D\ge2\) is an integer. The one-vertex graph has doubling constant one, so we assume that \(G\) has at least two vertices. Write \(x\sim y\) for adjacency, \(d\) for graph distance, and \(d_x\) for the degree of \(x\). The simple random walk kernel has \(P(x,y)=1/d_x\) if \(x\sim y\) and zero otherwise. A kernel acts on functions by \(Pf(x)=\sum_y P(x,y)f(y)\). With \(I\) the identity, \(Q=(I+P)/2\) is the half-lazy kernel. Its one-step law from \(x\) is \(Q_x=Q(x,\cdot)\).

For laws \(\mu,\nu\), their \(1\)-Wasserstein distance \(W_1(\mu,\nu)\) is the infimum of \(\sum_{v,w}d(v,w)\pi(v,w)\) over joint laws \(\pi\) with marginals \(\mu,\nu\). The infimum is attained for the finitely supported laws \(Q_u,Q_x\). We assume nonnegative Ollivier--Ricci curvature for \(Q\) \cite{ollivier}, meaning
\begin{equation}\label{eq:curvature}
 W_1(Q_u,Q_x)\le1\qquad(u\sim x),
\end{equation}
Write \(B(o,R)=\{x\in V:d(o,x)\le R\}\) for the closed ball. A graph is volume doubling if a finite constant \(C_G\) bounds \(|B(o,2R)|/|B(o,R)|\) for every \(o\in V\) and every real \(R>0\).

\begin{theorem}\label{thm:main}
Let \(G\) be a connected simple graph of maximum degree at most \(D\) and nonnegative Ollivier--Ricci curvature. If \(G\) is triangle-free, then its counting measure is volume doubling with a constant depending only on \(D\).
\end{theorem}

\begin{corollary}\label{cor:finite-triangles}
Let \(G\) be a connected simple graph of maximum degree at most \(D\) and nonnegative Ollivier--Ricci curvature. If \(G\) has finitely many triangles, then its counting measure is volume doubling.
\end{corollary}

A counterexample to volume doubling under \eqref{eq:curvature} must therefore contain infinitely many triangles. Theorem~\ref{thm:main} also applies to nonbipartite triangle-free graphs, including those with five-cycles. Proposition~\ref{prop:localization} gives a quantitative constraint on the location of triangles in balls with large doubling ratios.

We work with degree volume \(m(W)=\sum_{x\in W}d_x\) for \(W\subseteq V\). Since \(|W|\le m(W)\le D|W|\), doubling for \(m\) gives doubling for counting measure. Section~\ref{sec:inward} proves the triangle-free result by comparing the mass accumulated at the center by an inward walk. For finite \(G\), the doubling ratio is at most \(|V|\). For infinite \(G\), Section~\ref{sec:local} combines a local version of the inward comparison with a boundary estimate. When \(G\) has at least one triangle, this argument gives a doubling constant depending only on \(D\) and the graph-distance diameter of the set of vertices on triangles.

\section{Triangle-free graphs}\label{sec:inward}

Fix a root \(o\) and set \(h(x)=d(o,x)\). Layer \(j\) consists of vertices with height \(h(x)=j\). An edge joins vertices in the same or consecutive layers. Write \(u\to x\) for an outward edge, meaning \(u\sim x\) and \(h(x)=h(u)+1\). Then \(u\) is a parent of \(x\), and \(x\) is a child of \(u\). Let \(\mathcal C(x)\) be the set of children of \(x\), \(k_x\) the number of its parents, and \(p_A(x)=|\mathcal C(x)\cap A|\) the number of its children in a set \(A\subseteq V\). Every vertex other than \(o\) has a parent, by taking the preceding vertex of a shortest path from \(o\).

The inward walk \(K\) moves from \(x\) to each parent with probability \(1/d_x\) and holds with probability \(1-k_x/d_x\). The root \(o\) is absorbing, so the walk stays there once it arrives. If the mass at \(x\) is \(d_x f(x)\), the retained mass there is \(d_x(1-k_x/d_x)f(x)\). Each child \(y\) sends \(d_y f(y)/d_y=f(y)\) to \(x\). Write \(\ind_A\) for the indicator of \(A\). Dividing the new mass by \(d_x\) gives the density update \(T\). The density \(f_t\) at time \(t\) comes from starting with density one at every vertex.
\begin{equation}\label{eq:operator}
 (Tf)(x)=\left(1-\frac{k_x}{d_x}\right)f(x)+\frac1{d_x}\sum_{y\in\mathcal C(x)} f(y),
 \qquad f_t=T^t\ind_V \quad(t\in\mathbb Z_{\ge0}).
\end{equation}
Here \(T^t\) means \(t\) successive updates, with \(T^0=I\). The holding term contributes the parent count \(k_x\) to the comparison of adjacent layers.

Call \(A\subseteq V\) closed under taking parents if it contains every parent of every vertex in \(A\). For such \(A\), the update \(T\ind_A\) is zero at a vertex outside \(A\), since that vertex has no child in \(A\). At a vertex \(x\in A\) it equals \(1+(p_A(x)-k_x)/d_x\). This suggests the following comparison.

\begin{lemma}\label{lem:local}
If \(u\to x\) lies in no triangle, then for every parent-closed \(A\) containing \(x\),
\begin{equation}\label{eq:additive}
 \frac{p_A(x)-k_x}{d_x}\le\frac{p_A(u)-k_u}{d_u}.
\end{equation}
If \eqref{eq:additive} holds on all outward edges for these sets, \(T\) preserves the class of nonnegative functions that are nonincreasing on outward edges.
\end{lemma}

\begin{proof}
Let \(j=h(u)\), so \(h(x)=j+1\). The sets of neighbors of \(u\) and \(x\) are disjoint, since a common neighbor would form a triangle with \(ux\). Define \(g\) on their union \(F_{ux}\) by
\[
\begin{array}{c|ccc}
 & \text{parents} & \text{children in }A & \text{other neighbors}\\ \hline
 \text{neighbors of }u&-1&1&0\\
 \text{neighbors of }x&0&2&1 .
\end{array}
\]
Here \(g(u)=0\) since \(u\) is a parent of \(x\), and \(g(x)=1\) since \(x\) is a child of \(u\) in \(A\). Each row gives the desired relative values after subtracting the value at its center. To use curvature we need \(g\) to be \(1\)-Lipschitz for the full graph distance, meaning \(|g(v)-g(w)|\le d(v,w)\) for all \(v,w\in F_{ux}\).

Along any edge the height changes by at most one, so \(d(v,w)\ge |h(v)-h(w)|\). Value \(-1\) occurs in layer \(j-1\), value \(2\) in layer \(j+2\), and value \(1\) in layers \(j+1\) and above. The pairs of values \((-1,2)\) and \((-1,1)\) therefore meet the distance bound. For the pair \((0,2)\), a vertex \(y\) of value \(2\) lies in layer \(j+2\) and belongs to \(A\). A vertex of value \(0\) lies in layer \(j+1\) or lower, so adjacency to \(y\) requires layer \(j+1\). There the vertices of value \(0\) are children of \(u\) outside \(A\). Adjacency to \(y\) would make such a vertex a parent of \(y\in A\), which puts it in \(A\). Figure~\ref{fig:layers} illustrates this restriction. Thus values \(0\) and \(2\) occur at distance at least two. All remaining value differences are at most one.

\begin{figure}[!htbp]
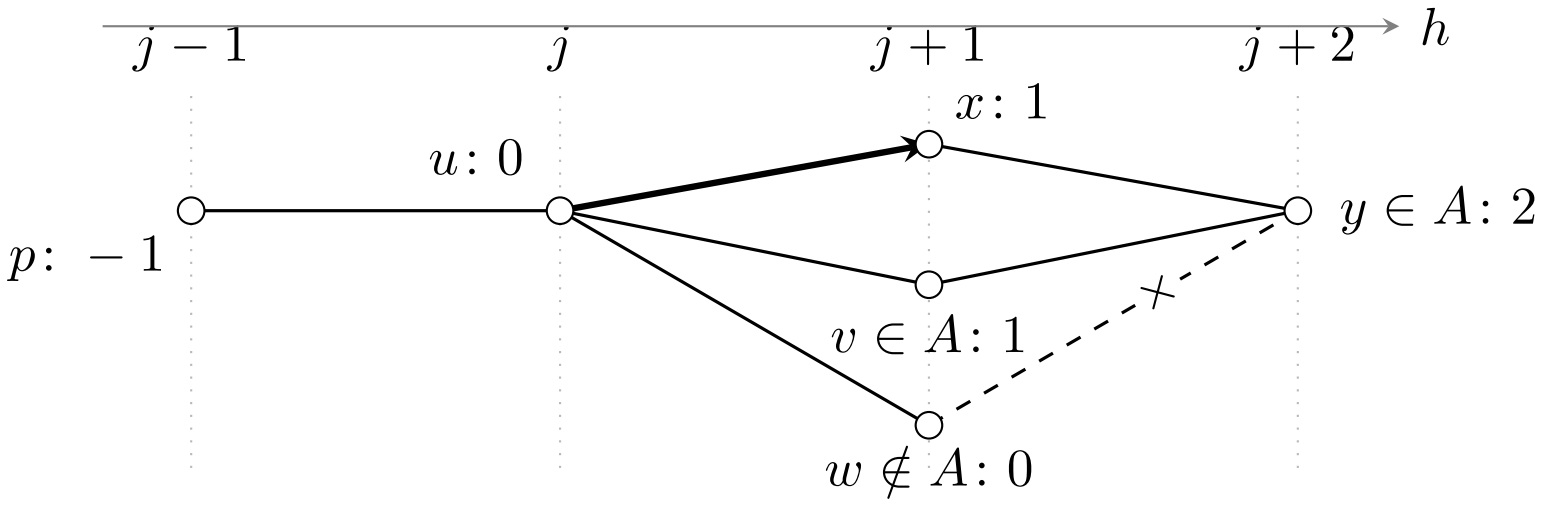

 \centering
 \LayerDiagram
 \caption{Values of \(g\) on four distance layers around the outward edge \(u\to x\). Here \(p\) is a parent of \(u\), \(v,w\) are children of \(u\), and \(y\in A\) is a child of \(x\). The crossed edge \(wy\) would make \(w\notin A\) a parent of \(y\in A\), forbidden by parent closure.}
 \label{fig:layers}
\end{figure}

Use the McShane extension \cite{mcshane}
\[
 \widetilde g(z)=\min_{v\in F_{ux}}\bigl(g(v)+d(v,z)\bigr).
\]
Each term in the minimum is \(1\)-Lipschitz in \(z\), so the minimum is too. For \(z\in F_{ux}\), every term is at least \(g(z)\), and \(v=z\) attains equality. For a coupling \(\pi\) of \(Q_u,Q_x\) minimizing the transport cost,
\[
 Q\widetilde g(x)-Q\widetilde g(u)
 =\sum_{v,w}\bigl(\widetilde g(w)-\widetilde g(v)\bigr)\pi(v,w)
 \le \sum_{v,w}d(v,w)\pi(v,w)\le1.
\]
Since \(\widetilde g(x)-\widetilde g(u)=1\) and \(Q=I+(P-I)/2\), this gives \((P-I)\widetilde g(x)\le(P-I)\widetilde g(u)\). Subtracting the center value in each row gives \(-1\) per parent and \(1\) per child in \(A\). All neighbors used by \(P\) are in \(F_{ux}\), where \(\widetilde g=g\). Thus
\[
 (P-I)\widetilde g(v)=\frac{1}{d_v}\sum_{w\sim v}(g(w)-g(v))
          =\frac{p_A(v)-k_v}{d_v}\qquad(v=u,x),
\]
which gives \eqref{eq:additive}. For \(A=V\) the local potential is \(h-j\), and the calculation gives the distance-Laplacian comparison used in the proof of Ding, Liu and Zhou \cite[Proposition~3.1]{ding-liu-zhou}, where the Laplacian here is \(P-I\). The freedom to choose \(A\) lets us apply the comparison to superlevel sets.

For a parent-closed \(A\), the preceding formula for \(T\ind_A\) gives \(T\ind_A(u)\ge T\ind_A(x)\) when \(x\in A\), since \(u\) then also lies in \(A\). When \(x\notin A\), the right side is zero. Now let \(f\ge0\) satisfy \(f(u)\ge f(x)\) on every outward edge \(u\to x\). Each strict superlevel set \(A_\lambda=\{x:f(x)>\lambda\}\), \(\lambda\ge0\), is parent-closed. The layer-cake identity \(f(x)=\int_0^\infty\ind_{A_\lambda}(x)\,d\lambda\) follows by integrating over \(0\le\lambda<f(x)\). Each row of \(T\) has finitely many terms, so applying \(T\) to this identity and integrating the indicator comparison proves that \(Tf\) has the same monotonicity. In particular it holds for every \(f_t\) when the additive comparison holds on all outward edges.
\end{proof}

To compare the densities at two times, fix a root and a parent-closed set \(\Omega\subseteq V\) containing the root. For this comparison, \(T\) is the density update on \(\Omega\), obtained from \eqref{eq:operator} by summing only over children in \(\Omega\), and \(f_t=T^t\ind_\Omega\) on \(\Omega\). Parent counts and degrees are those of the original graph. Taking \(\Omega=V\) recovers the full walk. Assume \eqref{eq:additive} on every outward edge in \(\Omega\) for all parent-closed \(A\subseteq\Omega\) containing its outer endpoint. Because all parents of vertices in \(\Omega\) remain in \(\Omega\), the indicator and superlevel-set argument of Lemma~\ref{lem:local} gives outward monotonicity of \(f_t\) on \(\Omega\).

A row of \(T\) can have sum bigger than one if a vertex has more children in \(\Omega\) than parents. At each round retain the vertices whose number of children in the preceding set is greater than their parent count. Define
\[
 U_0=\Omega,\qquad U_{a+1}=\{x\in\Omega:p_{U_a}(x)>k_x\}\quad(a\ge0).
\]
The test is monotone in its input set, so \(U_{a+1}\subseteq U_a\) by induction. The sets are also parent-closed. If \(U_a\) is parent-closed and \(x\in U_{a+1}\), then \(x\in U_a\). For a parent \(u\) of \(x\), apply \eqref{eq:additive} to \(U_a\). The left side is positive, so \(p_{U_a}(u)>k_u\), placing \(u\) in \(U_{a+1}\).

The counting theorem of Ding, Liu and Zhou \cite[Theorem~2.1]{ding-liu-zhou} applies here because \(P\) is irreducible with symmetric support and its half-lazy version satisfies \eqref{eq:curvature}. Its positive jump probabilities are at least \(1/D\), so the theorem gives a growth exponent of at most \(2D-2\) on the support graph \(G\). In particular,
\begin{equation}\label{eq:polynomial}
 |B(x,r)|\le(1+r)^{2D-2}\qquad(x\in V,\ r\ge0).
\end{equation}
The balls here are in the original graph, also when \(\Omega\) is a proper subset. As an exponential eventually exceeds a polynomial, choose an integer \(L\ge1\), depending only on \(D\), such that
\begin{equation}\label{eq:depth}
 (1+1/D)^{L-1}>D(1+L)^{2D-2}.
\end{equation}
We claim \(U_L=\varnothing\). If \(x\in U_L\), start at \(X_0=\{x\}\). Let \(X_j\) be the children of \(X_{j-1}\) in \(U_{L-j}\). Since \(x\in U_L\), the first set \(X_1\) contains a child and has total parent count \(w(X_1)\ge1\), where \(w(X)=\sum_{y\in X}k_y\). For \(1\le j<L\), each \(y\in X_j\) lies in \(U_{L-j}\) and has at least \(k_y+1\) children in \(X_{j+1}\). Count the edges from \(X_j\) to \(X_{j+1}\) by their initial vertices for a lower bound. Each terminal vertex receives at most as many of these edges as it has parents in the graph, so counting by terminal vertices bounds the same number above by \(w(X_{j+1})\). Hence
\[
 w(X_{j+1})\ge\sum_{y\in X_j}(k_y+1)\ge(1+1/D)w(X_j).
\]
The last inequality uses \(k_y\le D\). Therefore \(w(X_L)\ge(1+1/D)^{L-1}\), but \(X_L\subseteq B(x,L)\) and \eqref{eq:polynomial} give \(w(X_L)\le D(1+L)^{2D-2}\), contradicting \eqref{eq:depth}.

Let \(b(x)\) be the last round \(a\) with \(x\in U_a\), and write \(E_a=\{x:b(x)=a\}\) and \(E_{<a}=\bigcup_{0\le c<a}E_c\). Each class \(E_a\) can meet several distance layers. By parent closure, \(b(x)\) cannot increase along an outward edge. For \(x\in E_a\), at most \(k_x\) children are in \(U_a\), since \(x\notin U_{a+1}\). In particular there are at most \(k_x\) children in \(E_a\).

In the matrix of \(T\), a row is indexed by the vertex receiving the updated value and a column by a vertex whose density is read. For rows indexed by \(E_a\), denote the block with columns in \(E_a\) by \(S_a\) and the block with columns in \(E_{<a}\) by \(B_a\). These blocks exhaust the row because \eqref{eq:operator} reads the value at the vertex and at its children, which have index at most \(a\). The row sum of \(S_a\) at \(x\) is at most \(1-k_x/d_x+k_x/d_x=1\).

Write \(f|_W\) for the restriction to \(W\). One update is \(f_{t+1}|_{E_a}=S_a(f_t|_{E_a})+B_a(f_t|_{E_{<a}})\). Iterating this recursion \(s\) times gives
\begin{equation}\label{eq:expansion}
 f_{t+s}|_{E_a}
 =S_a^s(f_t|_{E_a})
  +\sum_{j=0}^{s-1} S_a^j B_a(f_{t+s-1-j}|_{E_{<a}}).
\end{equation}
The first term uses only the same class. The \(j\)-th summand uses \(j\) updates in the same class before reading lower-class values. Each evaluation uses a finite set of vertices.

\begin{lemma}\label{lem:time}
Under the above hypothesis on \(\Omega\), there is a constant \(C\) depending only on \(D\) such that for integers \(1\le t\le n\le2t\) and every \(x\in\Omega\),
\begin{equation}\label{eq:time}
 f_n(x)\le C f_t(x).
\end{equation}
\end{lemma}
\begin{proof}
Induct on \(a\), using a constant \(C_a\ge1\) valid on all classes through \(E_a\). In \(E_0\), \(f_{t+s}=S_0^t S_0^s\ind_{E_0}\le S_0^t\ind_{E_0}=f_t\) since \(S_0\) is nonnegative and \(S_0\ind_{E_0}\le\ind_{E_0}\). Take \(C_0=1\).

For \(a\ge1\), first take \(t\ge2\) and \(1\le s\le\lfloor t/2\rfloor\). Each row of \(S_a^s\) reads \(f_t\) only at the original vertex or at vertices reachable along outward edges. These values are at most its value at the original vertex by Lemma~\ref{lem:local}. Since \(S_a\ind_{E_a}\le\ind_{E_a}\) and \(S_a\) is nonnegative, iteration gives \(S_a^s\ind_{E_a}\le\ind_{E_a}\). The first term of \eqref{eq:expansion} is therefore at most \(f_t|_{E_a}\).

For the second term, use \eqref{eq:expansion} a second time on the earlier interval from \(t-s\) to \(t\). The corresponding lower-class input in its \(j\)-th summand is \(f_{t-1-j}\). Since \(t-1-j\ge t-s\ge s\), the later time \(t+s-1-j\) is at most twice the earlier time. The lower-class induction hypothesis therefore compares these inputs with factor \(C_{a-1}\). Multiplying by the same nonnegative blocks \(S_a^j B_a\) and summing gives
\[
\begin{aligned}
 \sum_{j=0}^{s-1} S_a^j B_a(f_{t+s-1-j}|_{E_{<a}})
 &\le C_{a-1}\sum_{j=0}^{s-1} S_a^j B_a(f_{t-1-j}|_{E_{<a}})\\
 &=C_{a-1}\bigl(f_t|_{E_a}- S_a^s(f_{t-s}|_{E_a})\bigr)
 \le C_{a-1} f_t|_{E_a}.
\end{aligned}
\]
Adding the two bounds gives \(f_{t+s}|_{E_a}\le(1+C_{a-1}) f_t|_{E_a}\).

From any integer time \(v\ge2\) this estimate reaches \(\lfloor3v/2\rfloor\ge4v/3\). For \(v\ge3\) this follows from \(\lfloor3v/2\rfloor\ge(3v-1)/2\), and for \(v=2\) it follows from \(\lfloor3v/2\rfloor=3\). Thus, for \(t\ge2\), iterating \(v\mapsto\min\{n,\lfloor3v/2\rfloor\}\) from \(v=t\) reaches \(n\) in at most three steps, since \((4/3)^3>2\). For \(t=1\) the only nontrivial comparison is with \(n=2\). The diagonal entry of \(T\) is at most one and the child entries sum to at most \(|\mathcal C(x)|/d_x\le1\), so \(T\ind_\Omega\le2\ind_\Omega\). Applying the positive operator \(T\) gives \(f_2\le2f_1\). We can therefore take \(C_a=(1+C_{a-1})^3\). The classes range from \(E_0\) to \(E_{L-1}\), so \(C=C_{L-1}\) satisfies \eqref{eq:time}.
\end{proof}

\begin{proof}[Proof of Theorem~\ref{thm:main}]
Fix a root \(o\) and take \(\Omega=V\). Let \(\sigma\) be the first time the inward walk reaches \(o\), and write \(\mathbb P_z,\mathbb E_z\) for probability and expectation starting at \(z\). The walk must make exactly \(h(z)\) inward moves. Conditional on reaching a nonroot vertex \(x\), the waiting time up to and including the next inward move is geometric with success probability \(k_x/d_x\). Its mean is \(d_x/k_x\le D\). Each wait is almost surely finite, and summing these conditional means over the \(h(z)\) moves gives \(\mathbb E_z\sigma\le D h(z)\). Each move takes at least one step, so \(\sigma\ge h(z)\). The fraction of the initial mass \(d_z\) at \(z\) that is at \(o\) at time \(t\) is \(\mathbb P_z(\sigma\le t)\), since \(o\) is absorbing. Consequently
\[
 d_o f_t(o)=\sum_{z\in B(o,t)}d_z\,\mathbb P_z(\sigma\le t).
\]
Only \(z\in B(o,t)\) can contribute, so the sum is finite. If \(h(z)\le t/(2D)\), Markov's inequality gives \(\mathbb P_z(\sigma>t)\le D h(z)/t\le1/2\). For integer \(t\ge1\) this proves
\begin{equation}\label{eq:mass}
 \tfrac12\,m(B(o,t/(2D)))\le d_o f_t(o)\le m(B(o,t)).
\end{equation}

If \(G\) is triangle-free, Lemma~\ref{lem:local} and the time comparison with \(\Omega=V\) apply at every root. For real \(R\ge1\), take \(t=\lfloor R\rfloor\), \(n=4D\lceil R\rceil\), and \(M=\lceil\log_2(8D)\rceil\). Since \(t\ge1\), we have \(\lceil R\rceil\le t+1\le2t\), giving \(t\le n\le8Dt\), and \(n/(2D)\ge2R\). Apply \eqref{eq:time} at successive doublings of \(t\), stopping at \(n\) on the last step. This takes at most \(M\) steps and gives \(f_n(o)\le C^M f_t(o)\). The lower bound in \eqref{eq:mass} at \(n\) and the upper bound at \(t\le R\) yield
\[
 |B(o,2R)|\le m(B(o,2R))\le2d_o f_n(o)
 \le 2C^M d_o f_t(o)\le 2D C^M |B(o,R)|.
\]
For \(0<R<1\), the inner ball is a singleton and the outer ball has at most \(D+1\) points.
\end{proof}

\section{Graphs with finitely many triangles}\label{sec:local}

Assume throughout this section that \(G\) is infinite. Fix a center \(z\), an integer \(s\ge1\), and put \(N=4Ds\). Restrict the inward walk to \(B(z,N)\), with all layers now measured from \(z\). Keep the original degrees in the probabilities. Every parent of a vertex in the ball is still inside it, so the parent counts and holding probabilities are unchanged. In the density equation the only omitted terms are contributions from children beyond layer \(N\).

Suppose that \eqref{eq:additive} holds for each outward edge in \(B(z,N)\) and for every parent-closed subset \(A\) of this ball containing the outer endpoint. The ball itself is parent-closed, so \(A\) is also parent-closed in the full graph. Counting the children in \(A\) gives the same \(p_A(x)\) in the full graph and in the truncation. Thus Lemma~\ref{lem:time} applies with \(\Omega=B(z,N)\) and the same \(C\).

Every walk that reaches \(z\) by time \(N\) starts at distance at most \(N\) and never increases its distance to \(z\). The full walk and the truncation therefore give the same mass at \(z\) at times \(s\) and \(N\). Apply \eqref{eq:mass} at these times and compare them using \eqref{eq:time}. Because \(N/(2D)=2s\) and \(N/s=4D\), this gives
\begin{equation}\label{eq:local-doubling}
 m(B(z,2s))\le C_*\,m(B(z,s)),\qquad
 C_*=2C^{\lceil\log_2(8D)\rceil}.
\end{equation}
In particular, this holds if \(B(z,N+2)\) contains no triangle, by the local hypothesis of Lemma~\ref{lem:local}.

For a finite set \(W\), let \(\partial_E W\) be the set of full-graph edges with exactly one endpoint in \(W\). Using natural logarithms, define the logarithmic degree-volume ratio
\[
 q(o,R)=\log\frac{m(B(o,2R))}{m(B(o,R))}.
\]
The relative edge boundary of any nonempty set in \(B(o,R/2)\) gives an upper bound on \(q(o,R)\).

\begin{lemma}\label{lem:cut}
For every nonempty \(W\subseteq B(o,R/2)\) with \(R>0\),
\begin{equation}\label{eq:cut}
 q(o,R)\le512D+c_D R\,\frac{|\partial_E W|}{m(W)},\qquad c_D=576\cdot32D .
\end{equation}
\end{lemma}

\begin{proof}
Let \(A=B(o,R)\) and write \(q=q(o,R)\). The continuous-time walk makes \(P\)-steps at the times of a rate-one Poisson process. Conditioning on the number of steps up to real time \(t\ge0\) gives its heat kernel \cite[Section~20.1]{levin-peres}
\[
 H_t=e^{t(P-I)}=e^{-t}\sum_{j\ge0}\frac{t^j}{j!}P^j .
\]
Thus \(H_t(x,\cdot)\) is the time-\(t\) law from \(x\), and \(p_t(x)=(H_t\ind_A)(x)\) is its probability of being in \(A\). For \(t>0\) this probability lies in \((0,1)\) since the graph is connected and infinite and the Poisson clock permits any finite number of steps.

Write \(\mathrm{KL}(\mu\Vert\nu)=\sum_z\mu(z)\log(\mu(z)/\nu(z))\) for relative entropy. A term with \(\mu(z)=0\) is zero, and one with \(\mu(z)>0=\nu(z)\) is \(+\infty\). Zhou's entropy bound \cite[Theorem~2.6]{zhou} is for the continuous-time generator \(P-I\) on a connected graph of degree at most \(D\), with nonnegative curvature for the half-lazy kernel. Thus \eqref{eq:curvature} gives
\[
 \mathrm{KL}(H_t(x,\cdot)\Vert H_t(y,\cdot))
 \le a_D\left(\frac{d(x,y)^2}{t}+\frac{d(x,y)}{\sqrt t}\right),
 \qquad a_D=32D,\quad t>0.
\]
Following Zhou \cite[Proposition~4.1]{zhou}, group the laws \(\mu=H_t(x,\cdot)\) and \(\nu=H_t(y,\cdot)\) by membership in \(A\). On either block \(S=A\) or \(S=A^c\), the log-sum inequality \cite[Theorem~2.7.1]{cover-thomas} gives
\[
 \sum_{z\in S}\mu(z)\log\frac{\mu(z)}{\nu(z)}
 \ge \mu(S)\log\frac{\mu(S)}{\nu(S)}.
\]
All the masses \(\nu(z)\) are positive by the Poisson expansion. With \(a=p_t(x)\) and \(b=p_t(y)\), adding the two block bounds gives
\[
\begin{aligned}
 \mathrm{KL}(\mu\Vert\nu)
 &\ge a\log\frac{a}{b}+(1-a)\log\frac{1-a}{1-b}\\
 &=a\log\frac{1}{b}+(1-a)\log\frac{1}{1-b}
   +a\log a+(1-a)\log(1-a).
\end{aligned}
\]
In the last expression, the second term is nonnegative. Convexity of \(r\log r\) at \(a\) and \(1-a\) bounds the sum of the last two terms below by \(2(\tfrac12\log\tfrac12)=-\log2\). For \(x\in A\), \(y\in B(o,2R)\), we have \(d(x,y)\le3R\). Consequently
\[
 p_t(x)\log\frac1{p_t(y)}
 \le a_D\left(\frac{9R^2}{t}+\frac{3R}{\sqrt t}\right)+\log2 .
\]
For adjacent vertices \(y,z\), \(d_yP(y,z)=d_zP(z,y)=1\), and both sides vanish for nonadjacent vertices. Summing over \(y\) gives \(\sum_y d_yP(y,z)=d_z\). Iterating this identity and summing the nonnegative Poisson series gives \(\sum_y d_yH_t(y,z)=d_z\). Summing over \(z\in A\) yields \(\sum_y d_y p_t(y)=m(A)\). Average the last inequality for \(p_t(x)\log(1/p_t(y))\) over \(B(o,2R)\) with weights \(d_y/m(B(o,2R))\). The average of \(p_t(y)\) is at most \(m(A)/m(B(o,2R))=e^{-q}\). By Jensen's inequality for \(-\log\), the average of \(\log(1/p_t(y))\) is at least \(q\). Thus for every \(x\in A\),
\[
 p_t(x)q\le a_D\left(\frac{9R^2}{t}+\frac{3R}{\sqrt t}\right)+\log2 .
\]

If \(q<16a_D=512D\), \eqref{eq:cut} follows from the constant term. Otherwise \(q>0\), and we choose \(\tau=144a_D R^2/q\). Substitution gives the upper bound \(q/16+\sqrt{a_Dq}/4+\log2\) for \(p_\tau(x)q\). Since \(q\ge16a_D\), the second term is at most \(q/16\), and \(\log2<q/8\) since \(a_D=32D\). In particular \(p_\tau(x)\le1/2\) on \(A\).

To convert this escape estimate to a boundary estimate, use the spatial cutoff \(\psi(z)=\min\{1,\max\{0,2-2d(o,z)/R\}\}\). It equals one on \(B(o,R/2)\) and is at most \(\ind_A\). Its Lipschitz seminorm \(\Lip(\psi)=\sup_{y\ne z}|\psi(y)-\psi(z)|/d(y,z)\) is at most \(2/R\). Put \(v=-2\int_0^\tau H_t\psi\,dt\). Since \(P-I\) is bounded on bounded functions, we can integrate \(\frac{d}{dt}H_t\psi=(P-I)H_t\psi\) to get
\[
 (P-I)v=2(\psi-H_\tau\psi)\ge1\quad\text{on }B(o,R/2).
\]
Here we used \(H_\tau\psi\le H_\tau\ind_A=p_\tau\). On every edge \(yz\), a coupling of \(Q_y,Q_z\) with mean distance at most one bounds \(|Qf(y)-Qf(z)|\) by \(\Lip(f)\). Summing along a shortest path gives \(\Lip(Qf)\le\Lip(f)\). Since \(P-I=2(Q-I)\), the Poisson expansion also reads \(H_t=e^{-2t}\sum_{j\ge0}(2t)^jQ^j/j!\). This is a convex combination of powers of \(Q\), so each \(H_t\) contracts the seminorm. Integrating gives \(\Lip(v)\le 2\tau\Lip(\psi)\le4\tau/R=c_D R/q\).

Sum \((P-I)v(x)\ge1\) over \(x\in W\) with weight \(d_x\). Each internal edge contributes \(v(y)-v(x)\) and \(v(x)-v(y)\), which cancel. Every outgoing edge contributes at most \(\Lip(v)\). Hence
\[
 m(W)\le \sum_{\substack{x\in W,\ y\notin W\\x\sim y}}(v(y)-v(x))
       \le \frac{c_D R}{q}|\partial_E W|.
\]
Since \(q>0\) and \(m(W)>0\), this gives \(q\le c_D R|\partial_E W|/m(W)\), which completes the proof of \eqref{eq:cut}.
\end{proof}

\begin{proposition}\label{prop:localization}
There is \(A_D<\infty\) depending only on \(D\) such that, if \(R\ge8\) and \(q(o,R)>A_D\), then for every \(z\in B(o,R/4)\) the ball
\[
 B\bigl(z,A_D R/q(o,R)\bigr)
\]
contains a triangle. More precisely, it contains an edge of a triangle at which the additive comparison fails for the layers centered at \(z\).
\end{proposition}

\begin{proof}
Write \(q=q(o,R)\) and fix \(z\in B(o,R/4)\). Let \(s\) be an integer with \(1\le s\le R/8\). If the additive comparison holds throughout the truncation at height \(N=4Ds\) about \(z\), then \eqref{eq:local-doubling} bounds the volume increase from \(B(z,s)\) to \(B(z,2s)\). We use this increase to find a ball \(W=B(z,j)\) of small boundary, with \(s\le j<2s\).

\begin{figure}[!htbp]
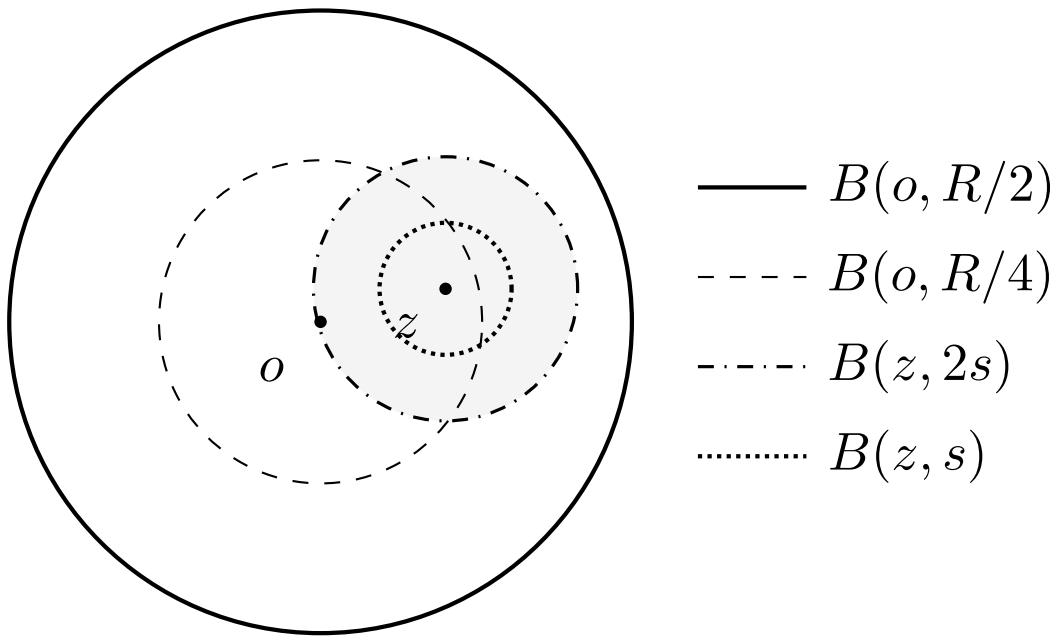

 \centering
 \BallDiagram
 \caption{Schematic of the ball inclusions used to apply the boundary estimate. The center \(z\) lies within \(R/4\) of \(o\), and \(2s\le R/4\). The chosen set \(W=B(z,j)\) lies between the two balls centered at \(z\), and hence inside \(B(o,R/2)\).}
 \label{fig:balls}
\end{figure}

An edge leaving \(B(z,j)\) ends in the next layer, and the degree volume of that layer counts all such edges. Therefore
\[
 \sum_{j=s}^{2s-1}|\partial_E B(z,j)|
 \le \sum_{j=s}^{2s-1}\bigl(m(B(z,j+1))-m(B(z,j))\bigr)
 \le C_*\,m(B(z,s)).
\]
Choose \(W\) to minimize \(|\partial_E B(z,j)|\) over the \(s\) choices. Its boundary is at most the average of the \(s\) terms above. Since \(m(W)\ge m(B(z,s))\), it follows that \(|\partial_E W|/m(W)\le C_*/s\). The triangle inequality gives \(W\subseteq B(z,2s)\subseteq B(o,R/2)\), as in Figure~\ref{fig:balls}. Lemma~\ref{lem:cut} then implies
\[
 q\le512D+c_D C_* R/s.
\]
To make this impossible for large \(q\), take \(s=\lceil4c_D C_*R/q\rceil\) when \(q>0\). For \(R\ge1\), at most \(\lfloor2R\rfloor-\lfloor R\rfloor\le R+1\le 2R\) one-step enlargements take \(B(o,R)\) to \(B(o,2R)\). Each enlargement multiplies cardinality by at most \(D+1\). Converting to degree volume gives a further factor at most \(D\), so
\[
 q\le K_D R,\qquad K_D=2\log(D+1)+\log D\quad(R\ge1),
\]
Suppose now that
\[
 q>\max\{16K_D,64c_D C_*,1024D\}.
\]
The first threshold gives \(R>16\), and the second gives \(s\le R/16+1\le R/8\). Also \(s\ge4c_D C_* R/q\). The boundary estimate then gives \(q\le512D+q/4<q\), using the third threshold.

Thus the additive comparison fails on an outward edge with both endpoints at height at most \(4Ds\). A parent-closed set witnessing this failure in the truncation also witnesses it in the full graph. By Lemma~\ref{lem:local}, the failure edge must lie in a triangle, whose third vertex is at height at most \(4Ds+1\). Finally,
\[
 4Ds+2\le16D c_D C_*\,\frac Rq+(4D+2)
        \le\bigl(16D c_D C_*+(4D+2)K_D\bigr)\frac Rq .
\]
Choose \(A_D\) to dominate the preceding threshold and this last coefficient. The claim follows for each \(z\) in the inner quarter-ball.
\end{proof}

\begin{proof}[Proof of Corollary~\ref{cor:finite-triangles}]
If there is at least one triangle, let \(F\) be the finite set of all vertices on triangles, \(d_0=\max_{y,w\in F}d(y,w)\) its diameter, and \(d(x,F)=\min_{y\in F}d(x,y)\). From any root \(o\), choose shortest paths to vertices at arbitrarily large distances. At each step, bounded degree lets us fix the next edge while retaining paths of arbitrarily large length. This constructs a geodesic ray from \(o\), an infinite path whose finite initial segments are shortest paths. Take the vertex \(z\) on the ray at distance \(\lfloor R/4\rfloor\) from \(o\). The triangle inequality through closest points in \(F\) to \(o\) and \(z\) gives
\[
 \lfloor R/4\rfloor\le d(o,F)+d_0+d(z,F).
\]
Thus at least one of \(o,z\) has distance at least \((\lfloor R/4\rfloor-d_0)/2\) from \(F\). For \(R\ge16(d_0+1)\), this is at least \(R/8-(d_0+1)/2\ge R/16\).

Both \(o\) and \(z\) belong to \(B(o,R/4)\). If \(q(o,R)>16A_D\) at such a radius, Proposition~\ref{prop:localization} puts a triangle within distance strictly less than \(R/16\) of the selected point, contradicting its distance from \(F\). Hence \(q(o,R)\le16A_D\) for all \(R\ge16(d_0+1)\), uniformly in \(o\). For smaller radii the bound \(q(o,R)\le K_D R\) for \(R\ge1\), together with the degree bound for \(R<1\), gives an upper bound depending on \(D,d_0\). Since \(|B(o,2R)|/|B(o,R)|\le D e^{q(o,R)}\), the required doubling constant has the same dependencies. If there are no triangles, apply Theorem~\ref{thm:main}.
\end{proof}

\par\medskip
\noindent\textbf{Acknowledgements.}
S. Bai is supported by NSFC grant no.~12301434. We thank Bobo Hua for his support.

\par\medskip
\noindent\textbf{Statement of AI Use.}
ChatGPT (OpenAI) was used under the direction of the authors to assist with exploring relevant research topics, English-language editing, and LaTeX formatting. The authors developed the mathematical ideas and results and take full responsibility for the content of the manuscript.

\bibliographystyle{amsplain}
\bibliography{references}
\end{document}

%% file: vd-figures.tex
\newcommand{\LayerDiagram}{%
\begin{tikzpicture}[x=1.22cm,y=.83cm,>=stealth,
  every node/.style={font=\small},
  point/.style={circle,draw,fill=white,inner sep=0pt,minimum size=5pt}]
  \foreach \xx/\layer in {0/{j-1},2/{j},4/{j+1},6/{j+2}}{
    \draw[gray!55,dotted] (\xx,-1.45)--(\xx,1.54);
    \node[above] at (\xx,1.55) {\(\layer\)};
  }
  \draw[->,gray] (-.48,2.07)--(6.55,2.07) node[right,black] {\(h\)};
  \coordinate (p) at (0,.6);
  \coordinate (u) at (2,.6);
  \coordinate (x) at (4,1.13);
  \coordinate (v) at (4,.01);
  \coordinate (w) at (4,-1.11);
  \coordinate (y) at (6,.6);
  \draw[semithick] (p)--(u) (u)--(v) (u)--(w) (x)--(y) (v)--(y);
  \draw[->,very thick] (u)--(x);
  \draw[dashed,semithick] (w)--(y) node[pos=.62,sloped,fill=white,inner sep=1pt] {\(\times\)};
  \foreach \vertex in {p,u,x,v,w,y}{\node[point] at (\vertex) {};}
  \node[below left=1pt] at (p) {\(p\colon -1\)};
  \node[above left=3pt] at (u) {\(u\colon 0\)};
  \node[above right=1pt] at (x) {\(x\colon 1\)};
  \node[below=2pt] at (v) {\(v\in A\colon 1\)};
  \node[below] at (w) {\(w\notin A\colon 0\)};
  \node[right=4pt] at (y) {\(y\in A\colon 2\)};
\end{tikzpicture}%
}

\newcommand{\BallDiagram}{%
\begin{tikzpicture}[x=1cm,y=1cm,scale=.78,
  every node/.style={font=\small},
  outer/.style={thick},quarter/.style={dashed},
  local/.style={dash dot,semithick},inner/.style={densely dotted,thick}]
  \coordinate (o) at (0,0);
  \coordinate (z) at (1.06,.28);
  \fill[gray!9] (z) circle[radius=1.12];
  \draw[outer] (o) circle[radius=2.64];
  \draw[quarter] (o) circle[radius=1.37];
  \draw[local] (z) circle[radius=1.12];
  \draw[inner] (z) circle[radius=.56];
  \fill (o) circle[radius=1.5pt] (z) circle[radius=1.5pt];
  \node[below left=3pt] at (o) {\(o\)};
  \node[below left=1pt] at (z) {\(z\)};
  \draw[outer] (3.20,1.14)--(4.12,1.14) node[right] {\(B(o,R/2)\)};
  \draw[quarter] (3.20,.38)--(4.12,.38) node[right] {\(B(o,R/4)\)};
  \draw[local] (3.20,-.38)--(4.12,-.38) node[right] {\(B(z,2s)\)};
  \draw[inner] (3.20,-1.14)--(4.12,-1.14) node[right] {\(B(z,s)\)};
\end{tikzpicture}%
}